\documentclass[11pt]{article}
\usepackage[T1]{fontenc}
\usepackage{lmodern,amsmath,amssymb,amsthm,mathtools,microtype}
\usepackage[margin=1in]{geometry}
\usepackage[dvipsnames]{xcolor}
\usepackage[colorlinks=true,linkcolor=MidnightBlue,citecolor=MidnightBlue,urlcolor=MidnightBlue]{hyperref}
\usepackage{fancyhdr}
\numberwithin{equation}{section}
\newtheorem{theorem}{Theorem}[section]
\newtheorem{proposition}[theorem]{Proposition}
\newtheorem{lemma}[theorem]{Lemma}

\newtheorem{definition}[theorem]{Definition}
\theoremstyle{remark}\newtheorem{remark}[theorem]{Remark}

\newcommand{\R}{\mathbb R}
\newcommand{\Z}{\mathbb Z}
\newcommand{\Met}{\mathcal{M}}
\newcommand{\Metone}{\mathcal{M}_1}
\newcommand{\Diff}{\operatorname{Diff}}
\newcommand{\tr}{\operatorname{tr}}

\newcommand{\supp}{\operatorname{supp}}
\newcommand{\symtwo}{S^2T^\ast M}
\newcommand{\symtwox}{S^2T^\ast_x M}
\newcommand{\rmetricx}{S_+^2 T^\ast_x M}
\newcommand{\rmetric}{S_+^2 T^\ast M}
\newcommand{\einner}[1]{G^E_{#1}}
\newcommand{\edist}{d_E}

\title{The Metric Quotient of the Ebin Distance\\ by Diffeomorphisms is a Ray}
\author{Washington Mio \smallskip\\
\small Department of Mathematics, Florida State University \\
\small Tallahassee, FL 32306-4510 USA}
\date{}
\hypersetup{pdftitle={The Metric Quotient of the Ebin Distance by Diffeomorphisms is a Ray}}

\begin{document}
\maketitle\thispagestyle{plain}
\begin{abstract}
Let $M$ be a closed connected smooth manifold of dimension $n\ge1$.
We prove that the pseudometric induced by the Ebin $L^2$ distance
on the space of orbits of smooth Riemannian metrics on $M$ by the action
of diffeomorphisms depends only on total volume and dimension, and obtain 
the exact formula for the quotient distance. In particular, the orbits of
metrics with the same volume come arbitrarily close. In fact, the same 
properties hold if the diffeomorphisms are 
required to be isotopic to the identity. Consequently, identifying zero-distance 
orbits gives the positive ray $(0,\infty)$ with its usual metric, whose completion 
is $[0,\infty)$.  On unit-volume metrics, vanishing persists if every metric 
along a deformation  path is required to have volume one. In dimensions 
$n \ge 2$, this answers  negatively a separation question by Clarke about 
orbits of smooth Riemannian  metrics by diffeomorphisms.


\end{abstract}

\section{Introduction}

Let $M$ be a closed connected smooth manifold of
dimension $n\ge 1$, closed meaning compact and without boundary.
Write $\Met$ for the space of all smooth Riemannian metrics on $M$ equipped
with Ebin's distance $d_E$ \cite{Ebin1970}. This distance is defined as the infimum of the 
length of smooth paths joining two Riemannian metrics, measured with respect to 
a weak $L^2$ Riemannian structure. In shape analysis, an object of core interest is
the moduli space of Riemannian metrics in which isometric Riemannian structures 
are identified. This can be formalized through the (right) action on $\Met$ of the group 
$\Diff (M)$ of smooth diffeomorphisms of $M$. If $g \in \Met$ and $\phi \colon M \to M$ 
is a diffeomorphism, then $g \cdot \phi \coloneqq\phi^\ast g$, the pullback metric 
given at each $x \in M$ by
\begin{equation}
(\phi^\ast g)_x (v,w) = g_{\phi(x)}(D\phi_x v,D\phi_x w).
\end{equation}
The Ebin distance is invariant under this action; that is,
$d_E(g,h) = d_E(\phi^\ast g, \phi^\ast h)$,
$\forall g,h \in \Met$ and $\forall \phi \in \Diff(M)$.
For any subgroup $\Gamma \subseteq \Diff(M)$, $\edist$ induces a pseudometric on 
the orbit space $\Met/\Gamma$ given by
\begin{equation} \label{eq:odist}
d_{E,\Gamma} ([g],[h]) = \inf_{\phi \in \Gamma} d_E (g,\phi^\ast h),
\end{equation}
where $[g]$ and $[h]$ denote the respective orbits of $g$ and $h$ under $\Gamma$. 
Besides the full diffeomorphism group, a subgroup $\Gamma$ of particular interest is 
$\Diff_0(M)$ that  consists of all diffeomorphisms smoothly isotopic to the identity map. 

Let
\begin{equation}
\Metone = \{g \in \Met \colon \mu_g (M)=1\},
\end{equation}
be the unit-volume subspace of $\Met$, where $\mu_g$ is the 
volume measure of $g$. On $\Metone$, an intrinsic Ebin distance $\hat{d}_E$ 
can be defined by taking the infimum of the length 
of smooth paths that lie entirely in $\Met_1$. As in \eqref{eq:odist}, for 
each subgroup $\Gamma \subseteq \Diff(M)$,  $\hat{d}_E$ induces 
a pseudometric
\begin{equation}
\hat{d}_{E,\Gamma} ([g],[h]) = \inf_{\phi \in \Gamma} \hat{d}_E (g,\phi^\ast h).
\end{equation}

For $g \in \Met$, let $V(g) \coloneqq \mu_g(M)$ be the $g$-volume of $M$.
\begin{theorem}\label{thm:main}
For every $g,h\in\Met$ and any subgroup
$\Diff_0(M)\subseteq \Gamma \subseteq\Diff(M)$,
\[
 d_{E,\Gamma}([g],[h]) =\frac4{\sqrt n}\left|\sqrt{V(g)}-\sqrt{V(h)}\right|.
\]
Moreover, if $g,h \in \Metone$, then the following stronger assertion holds:
\[
 \inf_{\phi\in\Diff_0(M)} \hat{d}_E(g,\phi^*h)=0.
\]
\end{theorem}

By {\em metric quotient} under $\Gamma$, we mean the space obtained from
the orbit space $\Met/\Gamma$ by identifying any two orbits with 
$d_{E,\Gamma}([g],[h])=0$. Through the observable $r(g)=4\sqrt{V(g)}/\sqrt n$, 
for $\Diff_0(M) \subseteq \Gamma \subseteq \Diff(M)$, Theorem \ref{thm:main} 
identifies the  metric quotient  isometrically with $(0,\infty)$ with its usual metric 
$d(a,b) = |a-b|$. The ray in the title of the paper is the positive ray $(0,\infty)$ for 
smooth metrics.  The completion of the metric quotient can therefore be identified 
with $[0,\infty)$. The endpoint $0$ represents Riemannian volumes 
collapsing to zero. To be clear, for $n \ge 2$, the orbit space $\Met/\Gamma$
is not a ray: distinct isometry classes of metrics of equal volume remain
distinct as orbits, but have zero pseudodistance $ d_{E,\Gamma}$. 

\paragraph{Relation to earlier work.}
Ebin introduced the diffeomorphism-invariant weak $L^2$ Riemannian metric
and the smooth local structure of the diffeomorphism action in~\cite{Ebin1970}.
Freed and Groisser~\cite{FG1989}, and Gil-Medrano and
Michor~\cite{GMM1991}, developed its geodesic and curvature geometry, whereas
Clarke proved that $d_E$ separates smooth metrics \cite{ClarkeMetric2010}. 
For $M$ orientable, Clarke also identified the metric completion of $(\Met, d_E)$
as classes of finite-volume measurable positive semidefinite tensors
\cite{ClarkeCompletion2013}, and established explicit distance and
length minimizing geodesic formulas for that completion
\cite{ClarkeGeodesics2013}. These results concern the distance
between the native Riemannian tensors before accounting for the action of 
diffeomorphisms.

In Section~6 of~\cite[p.~90]{ClarkeGeodesics2013}, Clarke asks whether the
Ebin distance induces a metric space structure on the quotient by
orientation-preserving diffeomorphisms, and about its completion conditional 
on orbit separation. In an earlier paper \cite[\S4.3]{ClarkeMetric2011}, 
Clarke had already observed that unequal volume was the only obstruction 
he knew to two distinct diffeomorphism orbits having zero pseudodistance. 
For $n \ge 2$, Theorem~\ref{thm:main} gives a negative answer 
to the question on closed connected oriented manifolds, since every element
of $\Diff_0(M)$ preserves orientation. It also describes the completion
after zero-distance orbits have been identified. Theorem~\ref{thm:main},
however, contains a more general statement because it also applies to 
non-orientable manifolds.

We note that Michor and Mumford proved vanishing results for weak $L^2$ 
metrics on spaces of submanifolds, curves, and diffeomorphisms
\cite{MM2005,MM2006}. Their results provide a context for the
loss of separation under weak geometric distances in infinite dimensions. 
However, the present conclusion has a different nature: $d_E$ separates
smooth Riemannian metrics, while its orbit pseudodistance loses all information
except volume.

\paragraph{Organization.}
The proof of the main result matches finitely many coordinate balls covering 
almost all the volume of each metric. In suitable coordinates, the matching 
preserves  volume densities and makes the metric tensors uniformly close 
on these balls.  A small-support estimate controls the remaining discrepancy. 
The arguments are organized as follows. Section \ref{sec:prelim} sets up 
notation and terminology, and recalls the definitions of Ebin length and distance. 
Section \ref{sec:basic} reviews some established facts about the Ebin distance, 
including some elementary consequences. Section~\ref{sec:extension} proves 
an extension result that realizes matching of balls by a single diffeomorphism,
and Section~\ref{sec:proof}  proves the main result.


\section{Preliminaries} \label{sec:prelim}

Let $\symtwo \to M$ be the vector bundle whose fiber over $x \in M$ is
the vector space $\symtwox$ of all symmetric $(0,2)$-tensors on the tangent
space $T_x M$. The vector space $\Gamma(\symtwo)$ of all $C^\infty$ 
sections of $\symtwo$ is a Fr\'{e}chet space if equipped with the topology of 
uniform convergence of derivatives of all orders. Denote by 
$\rmetricx \subseteq \symtwox$ the open cone of all positive-definite symmetric 
$(0,2)$-tensors on $T_x M$ and let $\rmetric \subseteq \symtwo$ be the 
corresponding bundle of open cones
\begin{equation}
\rmetric \coloneqq \bigcup_{x\in M} \rmetricx.
\end{equation}

A {\em smooth Riemannian  metric} on $M$ is a $C^\infty$ section of $\rmetric$. 
We adopt the abbreviation $\Met$ for the space $\Gamma(\rmetric)$ of all 
smooth Riemannian metrics on $M$. $\Met$ is an open subset of 
$\Gamma(\symtwo)$ so it is a Fr\'{e}chet manifold whose tangent space 
$T_g \Met$ at any $g \in \Met$ can be canonically identified with $\Gamma(\symtwo)$. 

For $g\in\Met$, let $\mu_g$ be its Riemannian volume measure. The volume of a 
measurable set $U \subseteq M$ is thus given by $\mu_g(U)=\int_U d\mu_g$. We use 
the abbreviation $V(g) =\mu_g(M)$ for the $g$-volume of $M$. In local coordinates, 
the volume measure has the expression
$d\mu_g= \sqrt{\det(g_{ij})} \,|dx^1 \ldots dx^n|$, where $|\cdot|$ indicates that
this is a Lebesgue density that does not require the choice of an orientation.
The Ebin $L^2$ inner product on $T_g \Met$ is given by
\begin{equation} \label{eq:einner}
\einner{g} (k,\ell) = \int_M \tr\bigl((g^{-1}k)_x (g^{-1}\ell)_x \bigr)\,d\mu_g(x),
\end{equation}
for all $k,\ell \in T_g \Met = \Gamma(\symtwo)$. Here, $A=g^{-1} k$ denotes
the smooth field of self-adjoint (with respect to $g$) endomorphisms
$A_x \colon T_x M \to T_x M$ uniquely characterized by
\begin{equation}
 g_x(A_xv,w)=k_x(v,w),
\end{equation}
$\forall v,w \in T_x M$. The field $g^{-1}\ell$ is defined similarly. The associated 
Ebin norm is denoted $\|\cdot\|_{E,g}$. The Ebin inner product induces 
a weak Riemannian structure on $\Met$, meaning that at $g\in \Met$,
the Ebin norm induces a topology on $T_g \Met$ weaker than its $C^\infty$ 
topology. The Ebin length of a smooth path $\gamma \colon [0,1] \to \Met$ is 
defined as
\begin{equation}
L_E (\gamma) \coloneqq \int_0^1 \|\dot{\gamma}_t\|_{E,{\gamma_t}} \,dt,
\end{equation}
where $\gamma_t \coloneqq \gamma(t)$. The Ebin distance between $g,h \in \Met$ 
is given by
\begin{equation}
\edist (g,h) \coloneqq \inf_\gamma L_E(\gamma),
\end{equation}
where the infimum is taken over all smooth paths $\gamma$ in $\Met$
with $\gamma(0)=g$ and $\gamma(1)=h$. Similarly, on $\Metone$, an intrinsic 
Ebin distance $\hat{d}_E$ is defined by
\begin{equation}
\hat{d}_E (g,h) \coloneqq \inf_\gamma L_E(\gamma),
\end{equation}
where the infimum is taken only over smooth paths in $\Metone$ from $g$ to $h$.


\section{Known Facts and Basic Estimates} \label{sec:basic}

In this section, we collect established properties of the Ebin distance 
and some elementary consequences needed in our arguments. We 
include  proofs of some known facts to make our orbit-space constructions 
more complete, exhibit some paths in $\Met$ needed in our arguments,
and more clearly explain the nature of the constants in the formula for 
the distance between orbits.

\smallskip
We begin with a result due to Clarke.

\begin{lemma}[{\cite[Theorem~18]{ClarkeMetric2010}}] \label{lem:basic}
Let $M$ be an orientable manifold. The Ebin distance $d_E$ is a 
metric on $\Met$. 
\end{lemma}

The main content of Lemma \ref{lem:basic} is that $d_E$ separates 
points; that is, if $d_E(g,h)=0$, then $g=h$. The verification of other 
properties of a metric is standard. Clarke assumes that $M$ is orientable,
but separation in $\Met$ easily extends to non-orientable $M$. Indeed, 
let $\pi \colon \widetilde{M} \to M$ be the orientation double cover of $M$.
For a smooth path $\gamma$ of metrics on $M$, its pullback
is the path $t \mapsto \pi^\ast (\gamma_t)$ of metrics on $\widetilde{M}$,
which satisfies
\begin{equation}
L_E(\pi^\ast \gamma) = \sqrt{2}\, L_E (\gamma)
\end{equation}
so that 
\begin{equation}
d_E(\pi^\ast g, \pi^\ast h) \le \sqrt{2} \,d_E (g,h).
\end{equation}
Thus, if $d_E(g,h)=0$, then $d_E(\pi^\ast g, \pi^\ast h)$ also vanishes. 
Lemma \ref{lem:basic} applied to the orientable cover gives 
$\pi^\ast g = \pi^\ast h$. Since $\pi$ is a surjective local diffeomorphism, 
it follows that $g=h$.

\smallskip

The distance $d_E$ is invariant  under $\Diff(M)$; that is, for any
$g,h \in \Met$ and $\phi \in \Diff(M)$, $d_E (\phi^\ast g, \phi^\ast h)=d_E(g,h)$.
This follows from a direct verification and is part of Ebin's original construction
\cite{Ebin1970}. For any subgroup $\Gamma \subseteq \Diff(M)$, standard arguments
show that the function in  \eqref{eq:odist} is a well-defined pseudometric on the 
orbit space $\Met/\Gamma$. Moreover, for any scalar $c>0$,
\begin{equation} \label{eq:scalar}
 L_E(c\gamma)=c^{n/4}L_E(\gamma) 
 \quad \text{and} \quad
 \edist(cg,ch)=c^{n/4}\edist(g,h),
\end{equation}
for any smooth path $\gamma$ in $\Met$ and all $g,h \in \Met$. This
follows from the fact that multiplication by $c$ leaves 
$\gamma_t^{-1} \dot{\gamma}_t$ unchanged, whereas the volume density
gets multiplied by $c^{n/2}$.

The analogous assertions about  metric properties, diffeomorphism 
invariance, and orbit pseudometric hold  for the distance $\hat{d}_E$ 
on $\Metone$. We only remark that if $g,h \in \Metone$, normalizing the 
linear path $\gamma(t) = (1-t)g+th$ by dividing it by $[V((1-t)g+th)]^{2/n}$ 
gives a path in $\Metone$ from $g$ to $h$ of finite Ebin length so that 
$\hat{d}_E(g,h)<\infty$. Since $\hat{d}_E(g,h) \ge d_E(g,h)\ge 0$ and
$d_E$ separates points, $\hat{d}_E$ also separates points.

\smallskip
Paths in $\Met$ of the type described in the next lemma are used in
the construction of conformal geodesics of the Ebin metric \cite{FG1989}; 
see also \cite[Proposition~2.2, p.~208]{ClarkeCompletion2013}.

\begin{lemma} \label{lem:conformal}
Let $r \colon M \times [0,1] \to \R$ be a strictly positive smooth function
and $g\in \Met$. The path $\gamma_t = r_t g$ in $\Met$, where
$r_t = r(\cdot,t)$, satisfies
\[
 \|\dot{\gamma}_t\|_{E,\gamma_t}^2
 =\frac{16}{n}\int_M|\partial_t(r_t^{n/4})|^2\,d\mu_g.
 \]
\end{lemma}

\begin{proof}
Direct substitution gives
\begin{equation}
 \|\dot{\gamma}_t\|_{E,\gamma_t}^2
 =n\int_M(\dot r_t/r_t)^2r_t^{n/2}\,d\mu_g
 =\frac{16}{n}\int_M|\partial_t(r_t^{n/4})|^2\,d\mu_g.
 \label{eq:scalar1}
\end{equation}
This proves the lemma.
\end{proof}


The next result is Clarke's Lipschitz estimate for the square
root of volume.

\begin{lemma}[{\cite[Lemma~2.5, p.~209]{ClarkeCompletion2013}}] 
\label{lem:volume}
If $g,h \in \Met$, then
\[
d_E(g,h)\ge \frac4{\sqrt n} \Big|\sqrt{V(g)}-\sqrt{V(h)}\,\Big|.
\]
Moreover, equality holds if $h=cg$, for any $c>0$.
\end{lemma}

\begin{proof}
For a smooth path $\gamma$ in $\Met$ from $g$ to $h$, write 
$A_t=\gamma_t^{-1}\dot{\gamma}_t$, $\mu_t = \mu_{\gamma_t}$
and $V_t=V(\gamma_t)$. Jacobi's
formula for the derivative of a determinant gives
$\partial_t d\mu_t=\tfrac12\tr(A_t)\, d\mu_t$.
Therefore,
\begin{equation} \label{eq:volderivative}
\dot V_t=\tfrac12\int_M\tr(A_t)\,d\mu_t.
\end{equation}
Applying Cauchy-Schwarz to the eigenvalues of $A_t$ gives
$(\tr A_t)^2\leq n\tr(A_t^2)$. Therefore,
\begin{equation}
\begin{split}
|\dot{V}_t| &\leq \frac{1}{2} \int_M |\tr A_t| \,d\mu_t 
\le \frac{1}{2} \sqrt{V_t} \Big( \int_M (\tr A_t)^2 \,d\mu_t \Big)^{1/2}\\
&\le \frac{1}{2} \sqrt{nV_t}\, \Big( \int_M \tr(A_t^2) \,d\mu_t \Big)^{1/2}
= \frac{1}{2} \sqrt{nV_t} \,\|\dot{\gamma}_t\|_{E,\gamma_t}.
\end{split}
\end{equation}
Thus,
\begin{equation} \label{eq:tderivative}
 \left|\frac{d}{dt}\sqrt{V_t}\right| = \frac{ |\dot{V}_t|}{2 \sqrt{V_t}} 
 \le \frac{\sqrt{n}}{4} \|\dot{\gamma}_t\|_{E,\gamma_t}.
\end{equation}
Since $\gamma$ is arbitrary, upon integration over $[0,1]$, 
\eqref{eq:tderivative} gives  
$d_E(g,h)\ge \frac4{\sqrt n} \Big|\sqrt{V(g)}-\sqrt{V(h)}\,\Big|$.
For $h=cg$, this inequality can be written as
\begin{equation} \label{eq:homothety}
d_E(g,cg) \ge \frac4{\sqrt n} \sqrt{V(g)} \,\big|c^{n/4}-1\big|.
\end{equation}
In Lemma \ref{lem:conformal}, taking $r_t$ such that
$r_t^{n/4}=1-t+tc^{n/4}$, we get a path from $g$ to $cg$ whose length
is precisely the right-hand side of inequality \eqref{eq:homothety}. 
This shows that
\begin{equation}
d_E(g,cg) \le \frac4{\sqrt n} \sqrt{V(g)} \,\big|c^{n/4}-1\big|,
\end{equation}
concluding the proof.
\end{proof}

The estimate in the next lemma is a smooth-cutoff version of Clarke's small-support
estimate \cite[Proposition~4.1, p.~222]{ClarkeCompletion2013}.

\begin{lemma} \label{lem:small}
Let $U\subseteq M$ be an open set and $g,h \in \Met$. If the support
$K\coloneqq \supp(h-g) \subseteq U$, then
\begin{equation}
 d_E(g,h)\leq\frac4{\sqrt n}
 \Big(\sqrt{\mu_g(U)}+\sqrt{\mu_h(U)}\, \Big).
 \label{eq:small}
\end{equation}
\end{lemma}

\begin{proof}
Choose a smooth function $\rho \colon M \to \R$ supported in $U$
such that $0\leq\rho\leq1$ and $\rho \equiv 1$ on a neighborhood of the 
compact set $K$. For $0<\delta<1$, put
$s_\delta=1-\rho+\delta\rho$. In Lemma \ref{lem:conformal} take
$r_t^{n/4}=1-t+ts_\delta^{n/4}$. Then, by \eqref{eq:scalar1}, we get a path 
$\gamma_1$ from $g$ to $s_\delta g$ whose length satisfies
\begin{equation}
L_E(\gamma_1) =  \frac4{\sqrt n}\|1-s_\delta^{n/4}\|_{L^2(d\mu_g)}
 \leq\frac4{\sqrt n}\sqrt{\mu_g(U)}.
\end{equation}
Next, take the path $\gamma_2 (t) = s_\delta((1-t)g+th)$. The derivative 
$\dot{\gamma}_2 = s_\delta (h-g)$ vanishes outside $K$, and 
$s_\delta=\delta$ on $K$. Letting $L_E(g,h)$ denote the (finite) length
of the linear path $(1-t) g+th$, we obtain
\begin{equation}
L_E(\gamma_2) = \delta^{n/4} L_E(g,h).
\end{equation}
Similar to $\gamma_1$, construct a path $\gamma_3$ from 
$s_\delta h$ to $h$ whose length satisfies
\begin{equation}
L_E(\gamma_3) \leq\frac4{\sqrt n}\sqrt{\mu_h(U)}.
\end{equation}
Concatenating the three paths (after flattening the end points
to keep the concatenation smooth) and letting $\delta \to 0$, we
obtain the desired upper bound.
\end{proof}

The final basic estimate is a direct consequence of the
(square root of) volume variation discussed above.

\begin{lemma} \label{lem:normalize}
Let $g,h\in\Metone$ and suppose $\gamma \colon [0,1] \to \Met$ is
a smooth path from $g$ to $h$ with $L_E(\gamma)=\ell <8/\sqrt{n}$. 
Then, $\beta_t=V(\gamma_t)^{-2/n} \gamma_t$ is a path in $\Metone$
with the same endpoints and
\[
 L_E(\beta)\le \frac{\ell}{1-\sqrt n\ell/8}.
 \label{eq:normal-length}
\]
\end{lemma}
\begin{proof}
Keeping the notation of Lemma \ref{lem:volume}, upon integration 
over the interval $[0,t]$, inequality \eqref{eq:tderivative} gives
\begin{equation}
\sqrt{V_t} \ge \sqrt{V_0} - \frac{\sqrt{n}}{4}
\int_0^t \|\dot{\gamma}_s\|_{E,\gamma_s}\,ds = 1- \sqrt{n}\ell_t/4,
\end{equation}
where $\ell_t$ is the Ebin length of $\gamma|_{[0,t]}$. Similarly,
integration over $[t,1]$ gives
\begin{equation}
\sqrt{V_t} \ge 1- \sqrt{n} (\ell-\ell_t)/4.
\end{equation}
Thus,
\begin{equation} \label{eq:sqrtvol}
\sqrt{V_t} \ge 1- \sqrt{n} \min \{\ell_t, (\ell-\ell_t)\}/4 \ge 1- \sqrt{n}\ell /8 >0.
\end{equation}
We have that
\begin{equation}
\beta_t^{-1} \dot{\beta}_t = V_t^{2/n} \gamma^{-1}_t
\Big(-\frac{2}{n} V_t^{-2/n}V_t^{-1} \dot{V}_t \gamma_t +
V_t^{-2/n} \dot{\gamma}_t\Big)
=\gamma_t^{-1} \dot{\gamma}_t - \frac{2\dot{V}_t}{n V_t} I,
\end{equation}
$d\mu_{\beta_t} = V_t^{-1} d\mu_{\gamma_t}$ and,
by \eqref{eq:volderivative}, $\int_M \tr A_t \,d\mu_{\gamma_t}=2\dot V_t$.
Thus, expanding the square,
\begin{equation} \label{eq:betanorm}
\|\dot{\beta}_t\|_{E,\beta_t}^2
=\int_M \tr\big((\beta_t^{-1} \dot{\beta}_t)^2\big) \,d\mu_{\beta_t}
=V_t^{-1}\left(\|\dot{\gamma}_t\|^2_{E,\gamma_t}-\frac{4\dot V_t^2}{nV_t}\right)
 \leq V_t^{-1} \|\dot{\gamma}_t\|^2_{E,\gamma_t}.
\end{equation}
Using \eqref{eq:sqrtvol} and \eqref{eq:betanorm}, upon integration, we get
\begin{equation}
L_E (\beta) \le \int_0^1 V_t^{-1/2} \|\dot{\gamma}_t\|_{E,\gamma_t}\,dt
\le \frac{\ell}{1-\sqrt n\ell/8}\,,
\end{equation}
proving the lemma.
\end{proof}

\section{Matching Balls and Volumes} \label{sec:extension}

We begin with a lemma that matches prescribed finite families of smoothly 
embedded disjoint disks by a single diffeomorphism. It is a direct application
of Hirsch's disk-isotopy theorem  \cite{Hirsch1976}. 

\medskip

Let $B_R \subseteq \R^n$ denote the open ball of radius $R$
about the origin and $\bar{B}_R$ its closure.

\begin{lemma} \label{lem:matching}
Assume $M$ has dimension $n\geq2$.
Suppose $e_i^j$, $1\leq i\leq N$, $j=0,1$, are smooth embeddings
of neighborhoods of $\bar{B}_1$ into $M$ such that the closed
images $e_i^j(\bar{B}_1)$ are pairwise disjoint for each fixed
$j$. Then, there exist $U_i\in O(n)$ and $\phi\in\Diff_0(M)$ such that
\[
\phi\circ e_i^0=e_i^1\circ U_i
\quad\text{on a neighborhood of }\bar{B}_1,
\]
for all $1 \le i \le N$, where $O(n)$ denotes the group of orthogonal
transformations of $\R^n$.

\end{lemma}

\begin{proof}
We apply Hirsch's theorem 
\cite[Chapter~8, Section~3, Theorem~3.2, p.~186]{Hirsch1976}
to a finite family of disks, as stated in the paragraph immediately
preceding the theorem. This result matches corresponding disks by a
single diffeomorphism isotopic to the identity. If $M$ is orientable, the 
corresponding parametrizations are required to have the same
orientation; if $M$ is nonorientable, no condition is imposed.

Since the disks in each of the given finite families are compact and disjoint, 
there is an  $R>1$ such that every $e_i^j$ is defined on a neighborhood
of $\bar{B}_R$, with the images $e_i^j(\bar{B}_R)$
pairwise disjoint for each fixed $j$. If $M$ is orientable, fix an
orientation and choose $U_i$ to be the identity or a reflection
so that $e_i^0$ and $e_i^1\circ U_i$ have the same orientation.
If $M$ is nonorientable, take $U_i=I$ for every $i$. The embeddings 
of $\bar{B}_1$ given by
\begin{equation}
 f_i^0(x)=e_i^0(Rx)
 \quad \text{and} \quad
 f_i^1(x)=e_i^1(RU_i x)
\end{equation}
have the property that, for each fixed $j$, the maps $f_i^j$ have disjoint
images. Applying Hirsch's  disk-isotopy theorem, we obtain 
$\phi\in\Diff_0(M)$ with $\phi\circ f_i^0=f_i^1$,
or equivalently,
\begin{equation}
 \phi\circ e_i^0=e_i^1\circ U_i
       \quad\text{on }\bar{B}_R.
 \label{eq:ball-extension}
\end{equation}
Since $R>1$, this gives the asserted equality on a neighborhood
of $\bar{B}_1$.
\end{proof}

For symmetric tensor fields $g$ and $h$ on an open set $U \subseteq M$, 
the notation $g \le h$ means that $g_x (v,v) \le h_x(v,v)$, for all
$x \in U$ and $v \in T_x M$.

\begin{definition}
Let $g \in \Met$ and $\psi \colon U \to \R^n$ be a local coordinate
system for $M$, where $U\subseteq M$ is open. Write $x \in \R^n$ 
for the coordinates of a point in $U$ and let $A(x) = (g_{ij}(x))$ be
the matrix of $g$ in coordinates.  Given $0<\eta<1$, $\psi$ is an 
$\eta$-adapted coordinate system
for $g$ if 
\[
d\mu_g = |dx_1 \ldots dx_n|
\quad \text{and} \quad
e^{-\eta}I\le A(x)\le e^\eta I,
\]
for any $x \in \psi(U)$.
\end{definition}

Such charts adapt $d\mu_g$ to the Euclidean volume measure exactly 
and $g$ to the Euclidean metric tensor approximately. 

\begin{lemma}[Existence of Adapted Charts] \label{lem:charts}
Let $g \in \Met$, $p\in M$, and $0<\eta<1$. There exists an
$\eta$-adapted chart for $g$ defined on a neighborhood $U$ of $p$. 
\end{lemma}
\begin{proof}
Choose local coordinates $x=(x_1,\ldots,x_n)$ that map $p$ to the 
origin such that the matrix $A(x)=(g_{ij}(x))$ of $g$ satisfies $A(0)=I$. 
Such coordinates can be obtained from any chart centered  at $p$ by a 
linear change of coordinates that makes the coordinate tangent
vectors $g_p$-orthonormal. In this chart,
\begin{equation} \label{eq:density}
 d\mu_g=a(x)\,|dx_1\cdots dx_n|,
\end{equation}
where $a(x)=\sqrt{\det A(x)}>0$ and $a(0)=1$. To make the density in 
\eqref{eq:density} constant, in a small coordinate 
cube centered at zero use the change of coordinates
\begin{equation}
 y_1(x)=\int_0^{x_1}a(s,x_2,\ldots,x_n)\,ds
 \quad \text{and} \quad
 y_j(x)=x_j, \text{\ for $2\leq j\leq n$}.
\end{equation}
The Jacobian matrix $Dy(x)$ satisfies $\det Dy(x)=a(x)>0$
and $Dy(0)=I$. By taking a smaller neighborhood if necessary,
the inverse function theorem ensures that $y$ is a coordinate system 
centered at $p$ with the property that
\begin{equation} \label{eq:lebesgue}
 d\mu_g= |dy_1\cdots dy_n|
\end{equation}
throughout the chart. Moreover, at $y=0$, the matrix of $g$ is still $I$ because
$Dy(0)=I$. By continuity, we may shrink the chart further so that its 
metric matrix $A(y)$ satisfies $e^{-\eta}I\le A(y)\le e^\eta I$,
proving the lemma.
\end{proof}

\begin{proposition} \label{prop:matching}
Let $n \ge 2$. Given $g,h\in\Metone$, $0<\eta<1$, and $\varepsilon>0$, there exist
$\phi\in\Diff_0(M)$ and a finite union $K$ of disjoint closed
coordinate balls such that: (i) $\mu_g(K)>1-\varepsilon$, and
(ii) on a neighborhood of $K$,
\[
 \phi^*d\mu_h=d\mu_g
 \quad \text{and} \quad
 e^{-2\eta}g\leq\phi^*h\leq e^{2\eta}g.
 \label{eq:matching}
\]
In particular,
\[
 \mu_{\phi^*h}(M\setminus K)=\mu_g(M\setminus K)<\varepsilon.
\]
\end{proposition}
\begin{proof}

\noindent
{\em Step 1.}
Let $U\subseteq M$ be open and write $\mu_g(U)=V>0$. Since
$M$ is compact, by Lemma \ref{lem:charts}, we can choose a 
finite cover of $M$ by $\eta$-adapted charts $W_1,\ldots,W_p$.
Construct the measurable sets
\begin{equation}
 E_j=(U\cap W_j)\setminus\bigcup_{k<j}W_k,
\end{equation}
$1\leq j\leq p$, which are disjoint and cover $U$. By inner regularity 
of the volume measure, there exist compact sets $K_j\subseteq E_j$ with
\begin{equation}
 \sum_{j=1}^p \mu_g(K_j)>\frac{3V}{4}.
\end{equation}
The nonempty $K_j$ are disjoint compact sets, each contained in 
$U\cap W_j$. Therefore, they admit mutually disjoint open neighborhoods 
$U_j$ whose closures lie in $U\cap W_j$. 

In the coordinates of $W_j$, consider the closed cubes
of a dyadic grid of side length $2^{-m}$ that are entirely
contained in the coordinate image of $U_j$, which are finite in number
for any fixed integer $m>0$. Writing $A_{jm}$ for the union of those
cubes, we have $\lim_{m\to \infty} \mu_g(A_{jm}) =\mu_g (U_j)$
because each point of $U_j$ lies in one of these cubes once the
mesh becomes sufficiently fine. The cubes have disjoint interiors,
and their faces have measure zero. Hence, for a sufficiently
fine mesh, the cubes selected over all $j$ have total volume
greater than $2V/3$.

To make the closed cubes themselves disjoint, shrink each of
this finite collection about its center by a common factor
$0<\lambda<1$. As shrinking multiplies the volume by
$\lambda^n$, choosing $\lambda$ sufficiently close to $1$ we 
can  keep their total volume greater than $V/2$.
The resulting closed coordinate cubes are all contained
in $U$ and are pairwise disjoint. If these cubes have coordinate side
length $\ell$, then their $g$-volumes are exactly $\ell^n$ because the
coordinate charts are adapted. By construction, taking $m$
sufficiently large, we can assume that $\ell$ is as small as needed.

\medskip
\noindent\emph{Step 2.}
Let $U_g, U_h \subseteq M$ be open sets with the same volume
in  their respective metrics; that is,
\begin{equation}
 \mu_g(U_g)=\mu_h(U_h)=V.
\end{equation}
Apply Step 1 to $U_g$ and $U_h$ to choose a sufficiently fine dyadic 
mesh so that both cube families have total volume larger than $2V/3$
and then a shrinking factor $0<\lambda <1$ sufficiently close to $1$ to
keep both total volumes greater than $V/2$. All resulting cubes
have side lengths $\ell = \lambda 2^{-m}$. Note, however, that the 
number of cubes in the families may differ. 

At the center of each cube, place a ball of radius $r=\ell/3$ whose 
volume is $\omega_n \ell^n/3^n$, where $\omega_n$ denotes the
volume of the unit ball in $\R^n$. Since the total volume of the cubes 
in each family is at least $V/2$, summing over the cubes shows that 
the balls in each family have total volume at least $c_nV$, where
\begin{equation}
 c_n=\frac{\omega_n}{2\,3^n}\in(0,1).
\end{equation}
This fraction depends only on the dimension $n$, not on the shapes 
of the open sets, the cubes' side length $\ell$, or the chosen radius $r$.
Let $N_g$ and $N_h$ be the number of balls obtained  for $U_g$ and 
$U_h$, respectively. Retaining $N=\min\{N_g,N_h\}$ balls from each
collection, we get families of balls, each with total volume 
$N \omega_n r^n$ and satisfying
\begin{equation}
 N\omega_n r^n
 =\min\{N_g\omega_n r^n,N_h\omega_n r^n\}\geq c_nV.
\end{equation}
Thus discarding excess balls does not lose the fixed-fraction volume
lower bound. Removing these $N$ closed balls
from $U_g$ and $U_h$, respectively, gives open sets with volume 
at most $(1-c_n)V$.

\medskip
\noindent\emph{Step 3.} The rest of
the proof uses an iterative argument that progressively covers more
of the volume of $M$ with a finite number of balls. Start with 
$U_g=U_h=M$, which  satisfy $\mu_g (U_g) = \mu_h (U_h)=V_0 =1$. 
Apply  Step 2 to get families of $N_1$ smoothly embedded closed balls,
all with the same coordinate radius, such that the complements of these 
families are open sets with the same volume $V_1$ satisfying 
\begin{equation}
V_1 \le (1-c_n)V_0 =1-c_n.
\end{equation}
Successively apply Step 2 to the complements of all closed balls
constructed in the previous steps. The volume $V_k$ of the complement of
all balls constructed through the $k$th step satisfies
$V_k \le (1-c_n)V_{k-1}$. Thus, $V_k \le (1-c_n)^k$. This ensures that after
enough iterations $V_k <\varepsilon$. If $V_k$ ever vanishes, we stop the 
iteration.

The number of balls constructed in each iteration for the metrics 
$g$ and $h$ is the same and they all have the same coordinate radius
and therefore the same volume. However, balls from different iterations 
may have distinct radii. If we denote by $N$ the total number of balls 
constructed through the last iteration, we can label the 
balls for $g$ and $h$ as $B^g_i$ and $B^h_i$, $1 \le i \le N$, so that $B^g_i$ 
and $B^h_i$ have the same coordinate radius $r_i>0$ and 
\begin{equation}
\mu_g(B^g_i) = \mu_h(B^h_i) =\omega_n r_i^n,
\end{equation}
for each $1 \le i \le N$. This gives a pairing between the two families that 
matches coordinate radii and volumes. By construction,
\begin{equation} \label{eq:ballvolume}
\mu_g\left(\bigcup_{i=1}^N B^g_i\right)>1-\varepsilon.
\end{equation}
We note that each ball lies inside an adapted chart. Since each family is 
finite and its closed balls are pairwise disjoint, their parameterizations 
extend to pairwise disjoint neighborhoods contained in the corresponding 
charts.

\medskip
\noindent
{\em Step 4.}
We now parameterize the closed balls $B^g_i$ and $B^h_i$ over the
unit ball $\bar{B}_1 \subseteq \R^n$ about the origin. Let 
$\psi^g_i \colon W^g_i \subseteq M \to \Omega^g_i \subseteq \R^n$
and $\psi^h_i \colon W^h_i \subseteq M \to \Omega^h_i \subseteq \R^n$
be adapted charts defined on a neighborhood of the balls $B^g_i$
and $B^h_i$, respectively. Denote by $c^g_i \in \Omega^g_i$ and 
$c^h_i \in \Omega^h_i$ the coordinates of the centers of $B^g_i$
and $B^h_i$, and let $r_i>0$ be their common coordinate radius. The
embeddings
\begin{equation}
e^g_i (x) \coloneqq (\psi^g_i)^{-1} (c^g_i +r_i x)
\quad \text{and} \quad
e^h_i (x) \coloneqq (\psi^h_i)^{-1} (c^h_i +r_i x)
\end{equation}
are defined on an open neighborhood of $\bar{B}_1\subseteq \R^n$ and 
have the property that $e^g_i (\bar{B}_1) = B^g_i$ and
$e^h_i (\bar{B}_1) = B^h_i$. Lemma \ref{lem:matching} guarantees 
the existence of $\phi \in \Diff_0(M)$ such that
\begin{equation} \label{eq:phi}
\phi \circ e^g_i = e^h_i \circ U_i,
\end{equation}
for all $1 \le i \le N$, where $U_i \in O(n)$. In the adapted coordinates, on 
a neighborhood of $B^g_i$, equality \eqref{eq:phi} translates to
\begin{equation}
\psi^h_i \circ \phi \circ (\psi^g_i)^{-1} (y) = c^h_i + U_i (y-c^g_i).
\end{equation}
Since this mapping has derivative $U_i \in O(n)$ and $|\det U_i|=1$, it 
preserves volume densities. Therefore, $\phi^\ast d\mu_h = d\mu_g$ 
on a neighborhood of $B^g_i$.
If $G,H$ are the matrix representations of $g$ and $h$ in the
coordinate charts, the construction in Step 1 ensures that at
each point of the chart they satisfy $e^{-\eta}I \le G\le e^\eta I$
and $e^{-\eta}I \le H\le e^\eta I$. Since the matrix of $\phi^\ast h$
is $U_i^T HU_i$, orthogonality gives $e^{-\eta}I \le U_i^T H U_i\le e^\eta I$.
Combining these inequalities, we obtain
\begin{equation} \label{eq:mcontrol}
 e^{-2\eta}G\le e^{-\eta}I \le U_i^{\mathsf T}HU_i\le e^\eta I \le  e^{2\eta}G,
\end{equation}
which holds on neighborhoods of the closed balls. In this expression, $G$
is evaluated at $y$ and $H$ is evaluated at $c_i^h + U_i (y-c_i^g)$.

Set $K=\bigcup_i B_i^g$. Inequality \eqref{eq:ballvolume} gives
$\mu_g (K)>1-\varepsilon$. The diffeomorphism $\phi \in \Diff_0(M)$ 
satisfies $\phi^\ast d\mu_h = d\mu_g$ and \eqref{eq:mcontrol}
translates to $e^{-2\eta} g \le \phi^\ast h \le e^{2\eta} g$, all in a
neighborhood of $K$. Since 
\begin{equation}
K = \bigcup_{i=1}^N B_i^g
\quad \text{and} \quad
\phi(K) = \bigcup_{i=1}^N B_i^h,
\end{equation}
it follows that
\begin{equation}
\begin{split}
\mu_{\phi^\ast h} (M\setminus K) &= \mu_h (M\setminus \phi(K)) \\
&=1-\sum_{i=1}^N \mu_h (B_i^h) 
= 1-\sum_{i=1}^N \mu_g (B_i^g) \\
&=\mu_g (M \setminus K) <\varepsilon.
\end{split}
\end{equation}
This concludes the proof.
\end{proof}

\section{The Metric Quotient} \label{sec:proof}

This section assembles the various constructions discussed above 
to prove  the main result. The argument employs a cutoff strategy 
that  separates the small Riemannian discrepancy on matched 
regions that contain most of the volume from larger differences 
on their small-volume complements.

\begin{proof}[Proof of Theorem~\ref{thm:main}]

In dimension $n=1$, $M$ is diffeomorphic to a circle, which we identify 
with $\R/\Z$. For $g,h \in \Met$, write
\begin{equation}
 g=a(\theta)^2\,d\theta^2
 \quad \text{and} \quad
 h=b(\theta)^2\,d\theta^2,
\end{equation}
where $a, b\colon \R \to \R$ are smooth positive functions of period 
one. Let $L_g=\int_0^1a(\theta)\,d\theta=V(g)$ and
$L_h=\int_0^1b(\theta)\,d\theta=V(h)$.
The normalized arclength functions
\begin{equation}
A(\theta)=\frac{1}{L_g} \int_0^\theta a(u)\,du
\quad \text{and} \quad 
B(\theta)=\frac{1}{L_h} \int_0^\theta b(u)\,du
\end{equation}
are smooth and increasing functions that satisfy
$A(\theta+1)=A(\theta)+1$ and $B(\theta+1)=B(\theta)+1$.
Therefore, $\Phi_0=B^{-1}\circ A$ descends to a diffeomorphism 
$\phi_0 \colon M \to M$. The linear interpolation $\Phi_t (\theta) \coloneqq
(1-t)\Phi_0(\theta)+t \theta$  gives an isotopy from $\Phi_0$ to the 
identity. Since $\Phi_t(\theta+1) = \Phi_t(\theta)+1$, the maps $\Phi_t$ 
descend to an isotopy from $\phi_0$ to $1_M$, showing that 
$\phi_0 \in \Diff_0(M)$. Differentiating $B(\Phi_0(\theta))=A(\theta)$
gives
\begin{equation}
b(\Phi_0(\theta))\Phi'_0(\theta)=\frac{L_h}{L_g}a(\theta),
\end{equation}
so that $\phi_0^*h=(L_h/L_g)^2g$.
Lemma~\ref{lem:volume} therefore yields
\begin{equation} \label{eq:circle}
d_E(g,\phi_0^*h)=4\left|\sqrt{L_g}-\sqrt{L_h}\right|.
\end{equation}
Lemma \ref{lem:volume} also shows that for any $\phi \in \Diff(M)$,
$d_E(g,\phi^*h)\ge 4\left|\sqrt{L_g}-\sqrt{L_h}\right|$. This last
inequality and \eqref{eq:circle} imply that
\begin{equation}
\inf_{\phi \in \Gamma} d_E(g, \phi^\ast h) 
= 4\left|\sqrt{L_g}-\sqrt{L_h}\right|,
\end{equation}
for any $\Diff_0(M) \subseteq \Gamma \subseteq \Diff(M)$.
The assertion about the distance $\hat{d}_E$ between
orbits follows from the observation that if $L_g=L_h=1$, then 
$\phi_0^\ast h=g$. Thus, the orbits of $g$ and $h$ are 
actually the same.

\medskip

For $n\ge 2$, we first treat the case $g,h \in \Metone$; that is, both 
metrics have unit volume. Given $0<\eta <1$ and $\varepsilon>0$, 
apply Proposition~\ref{prop:matching} and let $q=\phi^*h$. Choose 
a smooth cutoff function $\chi \colon M \to \R$ such that 
$\chi \equiv 1$ near $K$ (the disjoint union of closed balls described 
in the proposition), $0\le \chi\leq1$, and $\chi$ is supported
in a neighborhood of $K$ where
\begin{equation}
\phi^*d\mu_h=d\mu_g
 \quad \text{and} \quad
 e^{-2\eta}g\leq\phi^*h\leq e^{2\eta}g
 \end{equation}
 hold. Then,
\begin{equation}
 \ell=g+\chi(q-g)
\end{equation}
has the property that $\ell=q$ near $K$ and $\ell=g$ outside the
support of $\chi$. Moreover, on the support of $\chi$,
\begin{equation} \label{eq:lbound}
\ell = (1-\chi) g +\chi q \ge (1-\chi)e^{-2\eta}g + \chi e^{-2\eta} g
= e^{-2\eta} g.
\end{equation}
Similarly, $\ell \le e^{2\eta} g$. Therefore, $\ell$ is a smooth metric 
and $e^{-2\eta}g\leq \ell \leq e^{2\eta}g$ on all of $M$ because
$\ell=g$ outside the support of $\chi$.

Consider the linear path $\gamma_t=g+t(\ell-g)$. At each $x \in M$, the 
eigenvalues of  $\gamma_{t,x}^{-1}(\ell_x-g_x)$ have magnitude at most 
$e^{2\eta}(e^{2\eta}-1)$. Indeed, let $0\ne u \in T_xM$ satisfy 
$\gamma^{-1}_{t,x} (\ell_x-g_x) u = \sigma u$, with the eigenvector 
$u$ normalized to satisfy $g_x(u,u)=1$. Then,
\begin{equation} 
\ell_x (u,u) - 1=(\ell_x-g_x)(u,u) = \sigma \gamma_{t,x} (u,u) 
= \sigma \big(1+t \big(\ell_x (u,u)-1\big)\big). 
\end{equation}
Since $e^{-2\eta} \le \ell_x(u,u) \le e^{2\eta}$, writing $\lambda
= \ell_x(u,u)$, we have that any eigenvalue is of the form
\begin{equation} \label{eq:eigenvalue}
\sigma = \frac{\lambda-1}{(1-t) +t\lambda}.
\end{equation} 
The inequalities $e^{-2\eta} \le \lambda \le e^{2\eta}$ imply that
$|\lambda-1| \le e^{2\eta}-1$. Additionally,
$(1-t)+t\lambda \ge (1-t)e^{-2\eta} + t e^{-2\eta}= e^{-2\eta}$.
Therefore, \eqref{eq:eigenvalue} gives
$|\sigma| \le e^{2\eta}(e^{2\eta} -1)$. Since
\begin{equation}
\gamma_t = (1-t)g + t \ell \le (1-t)e^{2\eta} g + te^{2\eta}g
= e^{2\eta} g,
\end{equation}
the volume measures satisfy 
$d\mu_{\gamma_t}\le e^{n\eta}d\mu_g$.
Thus,
\begin{equation}
\|\dot{\gamma}_t\|_{E,\gamma_t} =\Big(\int_M \tr \big((\gamma_t^{-1} 
\dot{\gamma}_t)^2\big) \,d\mu_{\gamma_t}\Big)^{1/2}
\le \sqrt{n} e^{2\eta}(e^{2\eta}-1)e^{n\eta/2} \sqrt{V(g)} = 
\sqrt{n} e^{(2+n/2)\eta}(e^{2\eta}-1).
\end{equation}
Since $0<\eta <1$, this bound on the Ebin norm of $\dot{\gamma}_t$ gives
\begin{equation} \label{eq:ebin1}
\begin{split} 
 d_E(g,\ell)\le L_E(\gamma) &= \int_0^1 \|\dot{\gamma}_t\|_{E,\gamma_t} \,dt
 \le \sqrt{n}\,e^{(2+n/2)\eta}(e^{2\eta}-1)\\
 &\le \sqrt{n}\,e^{(2+n/2)}(e^\eta+1) (e^\eta-1) \\
 &\le \sqrt{n}\,e^{(2+n/2)}(e+1) e\eta = B_n \eta,
 \end{split}
\end{equation}
where $B_n = \sqrt{n}\,e^{(2+n/2)}(e^2+e)$ is a constant that depends
only on the dimension $n$.
Let $U=M\setminus K$. The support of $(\ell-q)$ is compact and
contained in $U$. Moreover,
\begin{equation}
 \mu_q(U)<\varepsilon
 \quad \text{and} \quad
 \mu_\ell(U)\leq e^{n\eta}\mu_g(U)<e^{n\eta}\varepsilon
 \le e^n \varepsilon.
\end{equation}
Hence, Lemma~\ref{lem:small} gives
\begin{equation} \label{eq:ebin2}
d_E(\ell,q) \le \frac{4}{\sqrt{n}} \Big( \sqrt{\mu_q(U)} 
+ \sqrt{\mu_\ell(U)}\,\Big) \le
\frac{4}{\sqrt{n}} \big(e^{n/2} +1\big) \sqrt{\varepsilon}.
\end{equation}
From \eqref{eq:ebin1}, \eqref{eq:ebin2} and the triangle inequality, we get
\begin{equation}
 d_E(g,\phi^*h)\leq
 B_n\eta+\frac4{\sqrt n}(e^{n/2}+1)\sqrt\varepsilon.
 \label{eq:vanish-bound}
\end{equation}
Letting $\eta$ and $\varepsilon$ tend to zero proves that,
for all $g,h \in \Metone$,
\begin{equation}
\inf_{\phi\in\Diff_0(M)}d_E(g,\phi^*h)=0.
\end{equation}

For the intrinsic distance between the orbits of $g,h \in \Metone$, choose a 
sequence $\phi_k \in \Diff_0(M)$ and smooth paths $\gamma_k$ 
from $g$ to $\phi_k^*h$ whose lengths $\ell_k$ tend to zero, as established
above. For $k$ sufficiently large, Lemma~\ref{lem:normalize} produces paths 
in $\Metone$ from $g$ to $\phi_k^\ast h$ whose lengths are no larger than 
$\ell_k/(1-\sqrt n\ell_k/8)$, which also tend to zero. This proves the assertion that
\begin{equation}
\inf_{\phi\in\Diff_0(M)}\hat{d}_E(g,\phi^*h)=0.
\end{equation}
For the general case $g,h \in \Met$, Lemma \ref{lem:volume}
gives the lower bound
\begin{equation}
d_E(g,\phi^\ast h) \ge \frac4{\sqrt n} \Big|\sqrt{V(g)}-\sqrt{V(\phi^\ast h)}\,\Big|
= \frac4{\sqrt n} \Big|\sqrt{V(g)}-\sqrt{V(h)}\,\Big|
\end{equation}
for any $\phi \in \Diff(M)$ because pullback by $\phi$ preserves volume. 
Hence,
\begin{equation} \label{eq:lower}
\inf_{\phi \in \Diff(M)} d_E(g,\phi^\ast h) 
\ge \frac4{\sqrt n} \Big|\sqrt{V(g)}-\sqrt{V(h)}\,\Big|.
\end{equation}
For the upper bound, let
\begin{equation}
\bar{h}=\left(\frac{V(g)}{V(h)}\right)^{2/n}h,
\end{equation}
whose volume satisfies $V(\bar{h})=V(g)$. Scale $g$ and $\bar{h}$
(by the same factor $c>0$) so that their volumes are normalized to one.
Then, the unit-volume argument above shows that the pseudodistance
between their $\Diff_0(M)$ orbits is zero. By \eqref{eq:scalar},
the same holds for the orbits of $g$ and $\bar{h}$; that is,
\begin{equation}
\inf_{\phi\in\Diff_0(M)}d_E(g,\phi^*\bar{h})=0.
\end{equation}
Given $\delta>0$, pick $\phi \in \Diff_0(M)$ such that
$d_E(g,\phi^\ast \bar{h})<\delta$. By Lemma \ref{lem:volume}
\begin{equation}
d_E(\phi^\ast h, \phi^\ast \bar{h}) =d_E(h, \bar{h})
=\frac{4}{\sqrt{n}} \Big|\sqrt{V(g)}-\sqrt{V(h)}\,\Big|,
\end{equation}
so that
\begin{equation}
d_E(g,\phi^\ast h) \le d_E (g,\phi^\ast \bar{h}) + 
d_E(\phi^\ast h, \phi^\ast \bar{h}) \le 
\delta +  \frac{4}{\sqrt{n}} \Big|\sqrt{V(g)}-\sqrt{V(h)}\,\Big|.
\end{equation}
Since $\delta>0$ is arbitrary, it follows that
\begin{equation} \label{eq:upper}
\inf_{\phi\in\Diff_0(M)} d_E(g,\phi^*h) \le 
\frac{4}{\sqrt{n}} \Big|\sqrt{V(g)}-\sqrt{V(h)}\,\Big|.
\end{equation}
Since the lower and upper bounds obtained in \eqref{eq:lower}
and \eqref{eq:upper} apply to any intermediate 
subgroup  $\Diff_0(M) \subseteq \Gamma \subseteq \Diff(M)$,
it follows that
\begin{equation}
 d_{E,\Gamma}([g],[h]) =\frac{4}{\sqrt{n}}\left|\sqrt{V(g)}-\sqrt{V(h)}\right|,
\end{equation}
as claimed.
\end{proof}

\begin{remark}
The diffeomorphism action on $\Met$  preserves the Ebin distance, 
but our main result shows that the closure of the orbit of $g \in \Met$
with respect to $d_E$ is $\{h \in \Met \colon V(h)=V(g)\}$.
Ebin's slice theorems (stated for orientable 
manifolds) are not in conflict with Theorem \ref{thm:main}, as they apply 
to stronger topologies: (i) the $H^s$ topology at a smooth metric
and $H^{s+1}$ topology for diffeomorphisms, for an integer $s>n/2+2$
\cite[Theorem~7.1, p.~30]{Ebin1970}; 
(ii) the  smooth $C^\infty$ topology
\cite[Theorem~7.4, p.~33]{Ebin1970}.
Convergence in either topology implies $d_E$ convergence, but
the converse fails. Although Ebin uses the weak $L^2$
inner product to construct slices, their neighborhood statements 
retain the stronger topologies \cite[p.~34]{Ebin1970}. 
\end{remark}


\section*{Acknowledgements}

This work was done while the author was visiting the Hausdorff Research
Institute for Mathematics, Bonn, Germany, as a participant in the 2026 Dual
Trimester Program on Geometric Statistics: Theory, Application, and Computation,
funded by the Deutsche Forschungsgemeinschaft (DFG, German Research Foundation) 
under Germany's Excellence Strategy -- EXC-2047/2 -- 390685813. The author 
thanks the HIM and the organizers for their hospitality and the 
engaging research atmosphere. 

This manuscript is one of the outcomes of several brainstorming sessions 
the author held with ChatGPT (OpenAI) concerning the moduli space of all 
Riemannian metrics on a manifold.

\end{document}